\documentclass[reqno,12pt]{amsproc}

\usepackage[top=3cm, bottom=3cm, left=2.54cm, right=2.54cm]{geometry}
\usepackage{amsmath,amsthm,amscd,amssymb,bbm,mathrsfs,latexsym,tikz,enumerate,verbatim,multirow,accents,graphicx}
\usepackage[colorlinks,linkcolor=red,urlcolor=blue,citecolor=blue,pagebackref,hypertexnames=false]{hyperref}

\newcommand{\mR}{\mathbb{R}}

\newlength{\dhatheight}

\def\Exp(#1){{\mathbb E}(#1)}

\def\inpr#1,#2{\t \hbox{\langle #1 , #2 \rangle} \t}

\def\ip<#1,#2>{\langle #1,#2 \rangle}

\def\paren(#1){\left( #1 \right)}

\def\sparen(#1){\Bigl ( #1 \Bigr )}
\def\ssparen(#1){ (#1) }
\def\st{\thinspace : \thinspace}

\newcommand{\bxi}{\boldsymbol{\xi}}

\newcommand{\zero}{\boldsymbol{0}}
\newcommand{\one}{\boldsymbol{1}}

\newcommand{\mr}{\mathop{\mathrm{mr}}}

\def\tv[#1,#2,#3]{{\begin{pmatrix} #1\\#2\\#3\end{pmatrix}}}
\def\fv[#1,#2,#3,#4]{{\begin{pmatrix} #1\\#2\\#3\\#4 \end{pmatrix}}}
\numberwithin{equation}{section}
\theoremstyle{plain}
\newtheorem{theorem}{{\bf Theorem}}[section]

\newtheorem{proposition}[theorem]{Proposition}

\theoremstyle{definition}
\newtheorem{definition}[theorem]{{\bf Definition}}

\newtheorem{example}[theorem]{Example}

\theoremstyle{remark}
\newtheorem{remark}[theorem]{Remark}
\numberwithin{equation}{section}

\allowdisplaybreaks

\begin{document}
\title{Roundness and generalized roundness of subsets of $S^1$}

\author[Ian Doust]{Ian Doust}
\email{i.doust@unsw.edu.au}
\address{School of Mathematics and Statistics, University of New South Wales, Sydney, NSW 2052, Australia}

\author[Anthony Weston]{Anthony Weston}
\email{aweston2@andrew.cmu.edu}
\address{Mathematical and Physical Sciences, Carnegie Mellon University Qatar, Education City, Qatar}

\begin{abstract}
  Let $(S^1,\delta)$ be the unit circle endowed with the arc-length metric. In this note we examine the possible values of the roundness and generalized roundness of subsets of $S^1$. In particular, for each $p \in [1,\infty]$, we show that there exists a subset $X_p \subseteq S^1$ whose maximal generalized roundness is $p$. Similarly, for each $p \in [1,\infty]$, we show that there exists a subset $X_p \subseteq S^1$ whose maximal roundness is $p$.
\end{abstract}

\subjclass[2020]{51K05, 30L05}
\maketitle

\section{Introduction}

In the 1960s Per Enflo \cite{En1,En2} introduced the concepts of roundness and generalized roundness for metric spaces. Each of these depends on a nonnegative parameter $p$, and the values of $p$ for which a space has roundness or generalized roundness can be used to deduce various geometric properties of the space. Much later Lennard, Tonge and Weston \cite{LTW} showed that a metric space $(X,d)$ has generalized roundness $p$ if and only if it is of $p$-negative type. This then tied Enflo's concepts into perhaps the most classical result in this area, the result of Schoenberg that says that a metric space embeds isometrically in a Hilbert space if and only if it is of $2$-negative type. 

The definitions of these concepts are given in the next section. For the moment it suffices to know that for any metric space $(X, d)$, the set $g(X,d)$ of all $p$ for which $(X, d)$ has $p$-negative type is a (possibly degenerate) closed interval of the form $[0, \wp(X, d)]$, where $\wp(X, d) \geq 0$, or it is $[0, \infty)$, in which case $\wp(X, d)$ is taken to be $\infty$. The situation for roundness is more complicated in that $r(X,d) = \{ p \st \text{$(X,d)$ has roundness $p$} \}$ need not be an interval. It is a direct consequence of the definitions that $g(X,d) \subseteq r(X,d)$. 

In \cite{DW-S1} the authors addressed the problem of identifying those subsets of the circle $S^1$ equipped with the arc-length metric which embed isometrically in $\ell_1$. A related question that arose in that study (see \cite[Section 4]{DW-S1}) was to determine what values of $\wp(X,\delta)$ can arise with $X \subseteq S^1$. It is straightforward to verify that $g(S^1,\delta) = r(S^1,\delta) = [0,1]$, and this ensures that for every subset $X \subset S^1$, $[0,1] \subseteq g(X,\delta)$ and $[0,1] \subseteq r(X,\delta)$. Among other results, we shall show here the following.

\begin{theorem}\label{All-p}
For all $p \in [1,\infty]$ there exists a subset $X_p \subseteq S^1$ such that $\wp(X_p,\delta) = p$.
\end{theorem}

\section{Definitions}

\begin{definition}\label{spnt}
Let $(X,d)$ be a finite metric space with $X = \{ x_{1}, x_{2}, \ldots x_{n} \}$ and let $p \geq 0$. Then
\begin{enumerate}
\item $(X,d)$ has \textit{roundness $p$} if for all $a_1,a_2,b_1,b_2 \in X$,
   \begin{equation}\label{roundness} 
   d(a_1,a_2)^p +d(b_1,b_2)^p 
       \le \sum_{1 \le i,j \le 2} d(a_i,b_j)^p;
  \end{equation}
\item $(X,d)$ has \textit{generalized roundness} $p$ if
     \[ \sum_{1 \le i < j \le m} d(a_i,a_j)^p
        + \sum_{1 \le i < j \le m} d(b_i,b_j)^p
        \le \sum_{1 \le i,j \le m} d(a_i,b_j)^p \]
        for every integer $m \geq 2$ and every choice of points
        $a_1,\dots,a_m,b_1,\dots,b_m \in X$;
\item  
$(X,d)$ is of \textit{$p$-negative type} if
   \begin{equation}\label{Dxixi2} \sum_{i,j} d(x_i,x_j)^p \xi_i \xi_j \le 0
   \end{equation}
whenever $\bxi = (\xi_1,\dots,\xi_n) \in \mR^n$ satisfies $\sum_i \xi_i = 0$. If the inequality in (\ref{Dxixi2}) is strict unless $\bxi = \zero$, then $(X,d)$ is said to be of \textit{strict $p$-negative type}.
\end{enumerate}
\end{definition}

For a general metric space $(X,d)$, the space is said to have any of the above properties if every finite subset of $(X,d)$ has that property. As earlier, we set 
\begin{align*}
   g(X,d) & = \{p \ge 0 \st \text{$(X,d)$ has generalized roundness $p$}\}, \\
   r(X,d) &= \{p \ge 0 \st \text{$(X,d)$ has roundness $p$}\}, \\
   \wp(X,d) &= \sup g(X,d), \\
   \mr(X,d) &= \sup r(X,d),
\end{align*}
where we allow the cases that $\wp(X,d) = \infty$ or $\mr(X,d) = \infty$. The quantity $\wp(X,d)$ is called either the \textit{maximal generalized roundness} or the \textit{supremal $p$-negative type} of $(X,d)$. Similarly, $\mr(X,d)$ is called the \textit{maximal roundness} of $(X,d)$. In places where the metric is clear, we may sometimes write $\wp(X)$ or $\mr(X)$. 

It follows immediately from the definitions that if $X_0 \subseteq X$, then $g(X,d) \subseteq g(X_0,d)$ and $r(X,d) \subseteq r(X_0,d)$, and so $\wp(X_0,d) \ge \wp(X,d)$ and $\mr(X_0,d) \ge \mr(X,d)$. It is also immediate that $g(X,d) \subseteq r(X,d)$. The triangle inequality shows that $[0,1] \subseteq r(X,d)$ for any metric space. The same need not be true for $g(X, d)$.

Note that if there exist $a_1,a_2,b_1 \in X$ such that $0 < d(a_1,a_2) = 2d(a_1,b_1) = 2d(a_2,b_1)$ (that is, $b_1$ is a metric midpoint for $a_1$ and $a_2$), then taking $b_2 = b_1$, one sees that (\ref{roundness}) fails whenever $p > 2$. So, for such metric spaces, we have $\wp(X,d) \le \mr(X,d) \le 2$. 

It should be noted that it is in general challenging to find the precise values of $\wp(X,d)$ or $\mr(X,d)$. The values of these constants are very sensitive to even small changes in the metric. For example, with $p$-norms on $\mR^3$ we have \cite{LTW}
  \[ \wp(\ell_p^3) 
    = \begin{cases}
       p,  & 1 \le p \le 2, \\
       0,  & 2 < p \le \infty.
       \end{cases} \]

For finite metric spaces, $\wp(X = \{x_1,\dots,x_n\},d)$ can often be found (at least numerically) using either S{\'a}nchez's formula \cite{San} or Robertson's formula \cite{Rob}. We shall use the latter. Given $p > 0$, we shall let $D_p = \bigl(d(x_i,x_j)^p \bigr)_{i,j=1}^n$ denote its $p$-distance matrix, and let $\one = (1,1,\dots,1)^T \in \mR^n$. The Cayley--Menger matrix $M_p$ is then defined to be 
  \[ M_p = \begin{pmatrix}
          0 & \one^T \\
          \one & D_p
          \end{pmatrix}.  
  \]

\begin{theorem}(\cite[Theorem~1.1]{Rob})\label{RobThm} 
Let $(X,d)$ be a finite metric space with $\wp(X,d) < \infty$. Then
  \[ \wp(X,d) = \min\{ p > 0 \st \det(M_p) = 0\}. \]
\end{theorem}

\section{Generalized roundness for subsets of $(S^1,\delta)$}

All the above quantities are invariant under scaling of the metric by a constant, so it is convenient to parameterize the circle as $S^1 = [0,2)$ so that antipodal points are distance $1$ apart under the arc-length metric $\delta$.

The following result is well known (see, for example, \cite[Section 2]{HKM}).

\begin{proposition}\label{antipodal}
Suppose that $X \subseteq S^1$ contains two pairs of antipodal points. Then $\wp(X,\delta) = \mr(X,\delta) = 1$. In particular, $\wp(S^1,\delta) = \mr(S^1,\delta) = 1$.
\end{proposition}

\begin{proof} Let $X_0 = \{a_1,a_2,b_1,b_2\} \subseteq X \subseteq S^1$ comprise two pairs of antipodal points, with $d(a_1,a_2) = d(b_1,b_2) = 1$, and $d(a_1,b_1) = t \le \frac{1}{2}$. Checking (\ref{roundness}), one sees that for $X_0$ to have roundness $p$ we need
  \[ 1 \le t^p + (1-t)^p. \]
This inequality only holds if $p \le 1$ and so $\wp(X_0,\delta) \le \mr(X_0,\delta) \le 1$.  

On the other hand, it is easy to isometrically embed $(S^1,\delta)$ in $L_1(S^1)$, and so 
  \[ 1 \ge \mr(X_0,\delta) \ge \mr(X,\delta)
      \ge \mr(S^1,\delta) \ge \mr(L_1(S^1)) = 1. \]
Since we also have $\wp(L_1(S^1)) = 1$, this completes the proof.
\end{proof}
 
If $X \subseteq S^1$, then $\wp(X,\delta) \ge 1$. A natural question was whether all the values $p \ge 1$ occur as the maximal generalized roundness for some subset of the circle. This is answered in the affirmative by Theorem~\ref{All-p}.

Before progressing to the proof, we shall make a few preliminary observations. Suppose that $X \subseteq S^1$.
\begin{enumerate}
  \item If $X$ contains exactly $2$ points, then $\wp(X,\delta) = \infty$. (The same is vacuously true in the trivial case that $X$ is a singleton.)
  
  \item If $X$ contains exactly $3$ points, then $(X,\delta)$ must embed isometrically in the two-dimensional Hilbert space $\ell_2^2$ and hence $\wp(X,\delta) \ge 2$.
  
  \item If $X$ contains four or more points, then it must have a three-point subset $X_0 = \{x_1,x_2,x_3\}$ which lies in some half-circle. With suitable labelling we then have $\delta(x_1,x_3) = \delta(x_1,x_2)+\delta(x_2,x_3)$ and this condition ensures that $\wp(X_0,\delta) = 2$. It follows then that $\wp(X,\delta) \le 2$.
\end{enumerate}

For connected subsets of the circle the possible values of $\wp(X,\delta)$ are very limited. The following is proved in \cite{DW-S1}; for completeness we include a proof here.

\begin{theorem}\label{connected} 
Let $m$ denote the one-dimensional Lebesgue measure on $S^{1}$. Suppose that $X$ is a (nonempty) connected subset of $S^1$. Then
  \[ \wp(X,\delta) = \begin{cases}
       1,  & \text{if $m(X) > 1$}, \\
      2,  & \text{if $m(X) \le 1$ and $X$ is not a singleton,} \\
      \infty,   & \text{if $X$ is a singleton.}
      \end{cases} \]
\end{theorem}

\begin{proof} Let $X$ be a connected subset of $S^1$. Since taking the closure does not affect the maximal generalized roundness, nor (for connected sets) the measure, we may as well assume that $X$ is closed and so $X$ is either all of $S^1$ or else it is isometric to $(X_t = [0,t],\delta) \subseteq S^1$ for some $t \in [0,2)$. As noted above, $\wp(S^1,\delta) = 1$ and $\wp(\{0\},\delta) = \infty$. 
If $0 < m(X) \le 1$, then $(X,t,\delta)$ is isometric to a nontrivial interval in the real line and so $\wp(X_t,\delta) = 2$. 

On the other hand, if $m(X) > 1$, then $X$ must contain two pairs of antipodal points and then Proposition~\ref{antipodal} ensures that $\wp(X_t,\delta) = 1$. 
\end{proof}

\begin{proof}[Proof of Theorem~\ref{All-p}]
In light of Theorem~\ref{connected}, it just remains to consider the cases $1 < p < 2$ and $2 < p < \infty$.

We shall start with the easier case, $p \in (2,\infty)$. For $\frac{1}{2} < t < \frac{2}{3}$, let $Z_t = \{0,t,2-t\}$, which has distance matrix
  \[ D = \begin{pmatrix}
      0   &   t   & t \\
      t   &  0    & 2-2t \\
      t   & 2-2t  & 0  
  \end{pmatrix}. \]
Forming the Cayley--Menger matrix and calculating its determinant we find
  \[ \det(M_p) = (2-2t)^p\bigl((2-2t)^p - 4t^p \bigr).\]
This has a single zero at
  \[ p = \wp(Z_t,\delta) = \frac{2 \log 2}{\log(2 - 2t) - \log t}
        = \frac{2 \log 2}{\log(2/t - 2)}.\]
As $t$ increases from $\frac{1}{2}$ to $\frac{2}{3}$, it follows that $\wp(Z_t,\delta)$ increases continuously from $2$ to $\infty$. 

It just remains then to show that if $1 < p < 2$, then the circle admits a subset who maximal generalized roundness if $p$. 
Fix $t \in (0,\frac{1}{2})$ and let $Y_t = \{0,t,1,2-t\}$. In this case the distance matrix is
  \[ D = \begin{pmatrix}
       0  & t  & 1  & t \\
       t  & 0  & 1-t  & 2t \\
       1  & 1-t  & 0  & 1-t \\
       t  & 2t  & 1-t & 0
  \end{pmatrix}.
  \]
The determinant of the Cayley--Menger matrix can then be calculated as
  \begin{align*}
  \det(M_p) = F(t,p) &= 2^{p+1} t^p \bigl(
      2 t^p(1-t)^p + 2t^p +2 (1-t)^p -t^{2p} -(1-t)^{2p} - 2^p t^p -1 \bigr)\\
      &= 2^{p+1} t^p \bigl(4t^{p}(1 - t)^{p} - (1 - t^{p} -(1 - t)^{p})^{2} - 2^{p}t^{p}\bigr). 
      \end{align*}
Thus, if we set
\begin{eqnarray}\label{gtp-eq}
G(t,p) & = & 4t^{p}(1 - t)^{p} - (1 - t^{p} -(1 - t)^{p})^{2} - 2^{p}t^{p},
\end{eqnarray}
we have $F(t,p) =  2^{p+1} t^p\, G(t,p)$
and clearly $F$ and $G$ have the same zeros for $0 < t < \frac{1}{2}$ and $1 < p < 2$. 

Fix $p_0 \in (1,2)$. Our first aim is to show that there exists $t(p_0) \in (0,\frac{1}{2})$ such that $G(t(p_0),p_0) = 0$. We then need to show that $p \mapsto G(t(p_0),p)$ has no zeros smaller than $p_0$. 

For $p \in (1, 2)$, set $r_{p} = \frac{4 - 2^{p}}{p^{2} + 4p}$ and $t_{p} = r_{p}^{1/(2 - p)}$.

\textbf{Claim:}  
$0 < t_{p} < \frac{1}{2}$ and $G(t, p) > 0$ for all $t \in (0, t_{p}]$.

For $p$ in the above range, $0 < r_{p} < 2/5 < 1$ and $\frac{1}{2 - p} > 1$. This shows that
  $0 < t_{p} = r_{p}^{1/(2 - p)} < r_{p} < 2/5 < 1/2$, establishing the first part of the claim.

Suppose now that $t \in (0, t_{p}]$. Let $w = 1 - (1 - t)^{p}$. It follows from Bernoulli's inequality that $(1 - t)^{p} > 1 - pt$,
  with the inequality being strict because $t < 1$ and $p > 1$. So we see that $w < pt$.
  Moreover, $(1 - t)^{p} < 1 - t$ because $0 < 1 - t < 1$ and $p > 1$. It follows that $w > t > t^{p}$.
  Hence,
  \begin{align}\label{est}
    G(t,p) & = 4t^{p}(1 - t)^{p} - (1 - t^{p} -(1 - t)^{p})^{2} - 2^{p}t^{p} \nonumber \\
    & = (4 - 2^{p})t^{p} -4t^{p} \delta - (\delta - t^{p})^{2} \nonumber \\
    & > (4 - 2^{p})t^{p} - 4pt^{p + 1} - p^{2}t^{2} \nonumber \\
    & \geq (4 - 2^{p})t^{p} - (p^{2} + 4p)t^{2},
  \end{align}
  where the last inequality follows because $t^{p + 1} \leq t^{2}$.

  Now suppose that $0 < t \leq t_{p}$. As $2 - p > 0$, we have
  $t^{2 - p} \leq t_{p}^{2 - p} = \frac{4 - 2^{p}}{p^{2} + 4p}$. In particular,
  $t^{2}(p^{2} + 4p) \leq (4 - 2^{p})t^{p}$, and this forces $G(t, p) > 0$ by (\ref{est}), completing the proof of the claim.

  Now as $ t \to {\frac{1}{2}}^-$, $G(t,p) \to 2^{2-p} - 2$, which is negative for $t$ in this range. The existence of a value $t(p_0) \in (0,\frac{1}{2})$ such that $G(t(p_0),p_0) = 0$ then follows from the claim and the intermediate value theorem.

In order to show that $\wp(Y_{t(p_0)},\delta) = p_0$ we now need to show that $f(p) =  G(t(p_0),p)$ has no zeros in $[1,p_0)$. To do this we shall prove that $\frac{\partial G}{\partial p} < 0$ for $p \in [1,2]$ and so $f$ has at most one zero in this range.

In what follows it is helpful to define $x = t^{p}$, $y = (1 - t)^{p}$, $L = \ln \frac{1}{t}$
  and $K = \ln \frac{1}{1 - t}$. Note that both $L$ and $K$ are positive due to the restrictions on $t$.
  By direct calculation, $\frac{\partial x}{\partial p} = -Lx$, $\frac{\partial y}{\partial p} = -Ky$ and
  $\frac{\partial}{\partial p}(2^{p}x) = 2^{p}x (\ln 2 - L)$.
  
  By expanding the square in the expression (\ref{gtp-eq}) for $G(t, p)$ we see that:
  \begin{align*}
    G(t, p) & = 2t^{p} + 2(1 - t)^{p} - 1 - (2t)^{p} - (t^{p} - (1 - t)^{p})^{2} \\
            & = 2x + 2y - 1 - 2^{p}x - (x - y)^{2}.
  \end{align*}
  
  By direct calculation,
  \begin{align}\label{est2}
  - \frac{\partial G(t, p)}{\partial p} & = x(2L(1 + y - x) - 2^{p}(L - \ln 2)) + 2yK(1 - y + x).
  \end{align}

  The second term on the right side of (\ref{est2}) is positive because $0 < y < 1$. So to show
  that $\frac{\partial G(t, p)}{\partial p} < 0$, it suffices to show that
  $B = 2L(1 + y - x) - 2^{p}(L - \ln 2) > 0$. As $1 \leq p \leq 2$ and $0 < t < \frac{1}{2}$,
  $y = (1 - t)^{p} \geq (1 - t)^{2}$, $x = t^{p} \leq t$ and $2^{p} \leq 4$. Moreover,
  $L - \ln 2 > 0$ because $\frac{1}{t} > 2$. So we see that:
  \begin{align*}
    B & \geq 2L(1 + (1 - t)^{2} - t) - 4(L - \ln 2) \\
      & = 4 \ln 2 - 2t(3 - t)L.
  \end{align*}

  However, noting that $tL = t \ln \frac{1}{t} \leq 1/e$, it follows that
  $2t(3 - t)L < 6tL \leq \frac{6}{e} < 4 \ln 2$. This determines that $B > 0$ and, hence,
  $\frac{\partial G(t, p)}{\partial p} < 0$. Thus the function $p \mapsto G(t, p)$ is strictly
  decreasing on the interval $[1, 2]$.

It follows then that $p_0$ is the only zero less than 2 of the determinant of the Cayley--Menger matrix for $Y_{t(p_0)}$ and hence that $\wp(Y_{t(p_0)},\delta) = p_0$.
\end{proof}

\section{Roundness of subsets of $(S^1,\delta)$}

The situation regarding roundness for subsets of $S^1$ is somewhat more complicated. Enflo \cite[page 254]{En3} gives an example (reproduced in Example~\ref{Enflo_ex} below) of a four-point metric space $(X,d)$ where $r(X,d) = [0,q_1] \cup [q_2,\infty)$ with $1 < q_1 < 2 < q_2$. Thus, unlike the situation for generalized roundness, $r(X,d)$ need not be an interval.
We do however have the following, which will follow immediately from Propositions~\ref{big_roundness} and \ref{little_roundness}.

\begin{theorem}
For all $p \ge 1$ there exists $X_p \subseteq S^1$ such that $r(X_p) = [0,p]$.
\end{theorem}

The extreme cases here are the same as for generalized roundness. The smallest set of roundness indices is $r(S^1,\delta) = [0,1]$, while if $X$ is any ultrametric subspace of $S^1$, then $\wp(X,\delta) = \infty$ and so $r(X,\delta) = [0,\infty)$. Examples of ultrametric subspaces are any sets with only one or two elements, or the equilateral triangle $\bigl\{0,\frac{2}{3},\frac{4}{3} \bigr\}$. In general, however, it is not true that $\mr(X,\delta) = \wp(X,\delta)$.

The simplest spaces to deal with are triangles.

\begin{proposition}\label{big_roundness}
For all $p \ge 2$ there exists $X_p \subseteq S^1$ such that $r(X_p) = [0,p]$.
\end{proposition}

\begin{proof}
For $0 < t \le \frac{1}{2}$, let $W_t = \{0,t,1\}$. There are only finitely many ways of choosing four points in $W_t$. Checking the expressions (\ref{roundness}) for all these shows that the maximum roundness occurs when $a_1 = 0$, $a_2 = 1$, $b_1 = b_2 = t$. For this configuration (\ref{roundness}) holds when
  \begin{equation}\label{Y_t-round} 
  1 \le 2t^p + 2(1-t)^p. 
  \end{equation}
For each $t$, there is a single value $p_t$ such that (\ref{Y_t-round}) holds if and only if $p \le p_t$ and so $\mr(W_t,\delta) = p_t$. It is easy to check that $p_{1/2} = 2$. As $t$ decreases to zero, $p_t$ moves continuously from $2$ to $\infty$. 
\end{proof}

\begin{remark}
For each of the spaces $W_t$ in the above proof, one can use Theorem~\ref{RobThm} to show that $\wp(W_t,\delta) = 2$, so these spaces give simple examples where the maximal roundness is strictly greater than the maximal generalized roundness.
\end{remark}

As in the previous section, the most difficult case is $1 < p < 2$. 
As in the proof of Theorem~\ref{All-p}, for $0 < t \le \frac{1}{2}$, let $Y_t = \{0,t,1,2-t\}$. 

\begin{proposition}\label{little_roundness}
For every $p \in [1,2]$ there exists a unique $t \in \bigl[\frac{1}{4},\frac{1}{2}\bigr]$ such that $r(Y_t,\delta) = [0,p]$.
\end{proposition}

\begin{proof}
From the proof of Theorem~\ref{All-p} we know that $\wp(Y_{1/4},\delta) \in (1,2)$. 

Let 
  \[ \Delta = \Bigl(\sum_{1 \le i,j \le 2} d(a_i,b_j)^p
                    - (d(a_1,a_2)^p+d(b_1,b_2)^p) \Bigr), \]
so that $(X,\delta)$ has roundness $p$ if $\Delta \ge 0$ for all possible choices of $a_i$ and $b_j$ in $X$.
There are only finitely many ways of choosing the $a_i$ and $b_i$ (allowing the choices to be repeated) and these give a short list of possible expressions for $\Delta$.
Most of these are clearly non-negative for all $p$. 

For $t = \frac{1}{4}$, the expressions which change sign are
   \begin{align*}
    &8^{-p}(4 - 2^p), \\   
    &8^{-p}(2 + 2 \cdot 7^p - 8^p), \rm{and} \\   
    &8^{-p}(2 + 2 \cdot 7^p - 8^p - 2^p). 
   \end{align*}
All three of these expressions are positive on $[0,2)$; the first clearly has a zero at $p = 2$ and is negative for $p > 2$. Thus $r(Y_{1/4},\delta) = [0,2]$. (Numerically, $\wp(Y_{1/4},\delta) \approx 1.345$.) 

When $t = \frac{1}{2}$ the space has two pairs of antipodal points and so $r(Y_{1/2},\delta) = [0,1]$.

Again, the challenging part of the computation is to show that every interval of the form $[0,p]$ with $1 < p < 2$ occurs as $r(Y_t,\delta)$ for some $t \in \bigl(\frac{1}{4},\frac{1}{2}\bigr)$.

To see this, suppose that $\frac{1}{4} \le t \le \frac{1}{2}$ and let $s = 1-t$. Checking the possible configurations, one finds that the only nontrivial condition for $(Y_t,\delta)$ to have roundness $p$ is that
\[ g_t(p) = 2t^p +2 s^p -1 -(2t)^p \ge 0. \]
Note that as $Y_t$ has a metric midpoint, we must have that $r(Y_t,\delta) \subseteq [0,2]$, so it suffices to examine $g_t$ on $[0,2]$.

Now
\[ g_t''(p) = t^p \bigl( 2 (\log t)^2 - 2^p (\log (2t))^2 \bigr) + 2 s^p (\log s)^2. \]
Thus $g_t$ is strictly convex if the term inside the parentheses is positive.
Let $L = | \log t | \in [\log 2,\log 4]$. For $p \in [0,2]$, $2^p \le 4$, so we have convexity if
\[ 2L^2 > 4(L-\log 2)^2. \]
This is easily verified since $L \le \log 4 < 1.4$. 

Now 
\begin{itemize}
\item[~] $g_t(0) = 2 > 0$, 
\item[~] $g_t(1) = 1-2t \ge 0$ with equality only at $t = \frac{1}{2}$, and
\item[~] $g_t(2) = 1-4t \le 0$ with equality only at $t = \frac{1}{4}$.
\end{itemize}
If $\frac{1}{4} < t < \frac{1}{2}$, then $g_t(0) > 0$, $g_t(1) > 0$ and $g_t(2) < 0$. The convexity implies then that $g_t$ has a unique root $q(t) \in (1,2)$ and that $g_t(p) \ge 0$ for all $p \in [0,q(t)]$. From the earlier computations we know that $g_{1/4}(2) = 0$ and $g_{1/2}(1) = 0$, giving the exact values of $q(\frac{1}{4})$ and $q(\frac{1}{2})$. It remains then to show that $q(t)$ takes on all the values in $(1,2)$. 

For $p > 1$,
\[ \frac{\partial g_t}{\partial t}(p)
 = 2p \bigl(t^{p-1} - s^{p-1} - (2t)^{p-1} \bigr). \]
As $s > t$, this is always strictly negative. Thus, if $\frac{1}{2} > t' > t$, then $g_{t'}(q(t)) < g_t(q(t)) = 0$. This ensures that $g_{t'}$ has a root in $(1,q(t))$. That is, $q(t') < q(t)$, so $q$ is decreasing on $\bigl[\frac{1}{4},\frac{1}{2}\bigr]$.

Suppose then that $t_0 \in \bigl(\frac{1}{4},\frac{1}{2}\bigr)$ and that $\epsilon > 0$. Let $p_1 = \max\{1,q(t_0)-\epsilon\}$. Then, as $q(t_0) > 1$, $p_1 < q(t_0)$ and so $g_{t_0}(p_1) > 0$. Note that $t \mapsto g_t(p_1)$ is continuous, and so there exists $\eta_1 > 0$ such that if $|t-t_0| < \eta_1$ then $g_t(p_1) > 0$. But this means that $p_1 < q(t)$ for all such $t$.

Similarly, let $p_2 = \max\{2,q(t_0)+\epsilon\}$, so that $g_{t_0}(p_2) < 0$. Arguing as above, this means that there exists $\eta_2 > 0$ such that if $|t-t_0| <\eta_2$, then $g_t(p_2) < 0$ and so $q(t) < p_2$. Untangling this, if we set $\eta = \min\{\eta_1,\eta_2\}$, then if $|t-t_0| < \eta$ we must have that
\[ q(t_0)-\epsilon \le p_1 < q(t) < p_2 \le q(t_0) + \epsilon \]
or $|q(t) - q(t_0)| < \epsilon$. The one-sided continuity at the endpoints follows similarly. Thus, for every $p \in [1,2]$ there exists a unique $t \in \bigl[\frac{1}{4},\frac{1}{2}\bigr]$ such that $r(Y_t,\delta) = [0,p]$.
\end{proof}

\begin{example}\label{Enflo_ex}
Up to a scaling, Enflo's example mentioned earlier can be realized as a subset of the circle: $X = \bigl\{\frac{45}{109},\frac{55}{109},\frac{163}{109},\frac{173}{109} \bigr\}$. As noted by Enflo, $X$ has roundness $p$ if
  \begin{equation}\label{enflo-ineqs}
     2 \cdot 10^p \le 2 + (10.8)^p + 9^p
  \qquad \text{and} \qquad 
    9^p + (10.8)^p \le 2 + 2 \cdot 10^p. \end{equation}
One can check that these fail when $p = 2$, but hold when $p = 3.45$. Indeed, in this case, $r(X,\delta)$ is of the form $[0,a] \cup [b,c]$ where $a \approx 1.922733$, $b \approx 3.447806$ and $c \approx 3.496972$. (Checking whether the inequalities hold for any particular value of $p$ can be made rigorous using interval arithmetic, so there is no issue with the statement that $r(X,\delta)$ is not connected. With a little more work one can prove that the first expression holds on a set of the form $[0,a] \cup [b,\infty)$, while the second holds on a set of the form $[0,c]$, so this proves the statement about the form of $r(X,\delta)$.)

One can tweak the values here to get different roundness sets. For example, if we now take $X = \bigl\{\frac{45}{109},\frac{55}{109},\frac{163}{109},\frac{173}{109} \bigr\}$, then the required inequalities are
   \[  2 \cdot 105^p \le 2\cdot 5^p  + 108^p + 100^p
  \qquad \text{and} \qquad 
    100^p + 108^p \le 2 + 2 \cdot 5^p + 2 \cdot 105^p. \]
One needs to use high-precision computation, but one can show that $r(X,\delta)$ is of the form $[0,a] \cup [b,c]$ where now $a \approx 1.424057$, and $b$ and $c$ are extremely close together:
\begin{align*}
b&\approx14.6393724217002472972,\\
c&\approx14.6393724217002473066.
\end{align*}
Indeed, if $X_t = \bigl\{t,\frac{55}{109},\frac{163}{109},2-t \bigr\}$, then it appears that as $t \to \frac{53}{109}^-$, the upper interval gets narrower and narrower and moves off to $\infty$, while the lower interval goes to $[0,1]$. This does not currently have a rigorous proof.
\end{example} 

\begin{example} 
It is worth noting that for a general metric space, $r(X,d)$ can be even more complicated than what we saw in the previous example. Consider two $4$-point metric spaces $X_1$ and $X_2$ with distance matrices
  \[  
D_1=\begin{pmatrix}0&1&0.884&0.104\\1&0&0.141&0.923\\0.884&0.141&0&0.782\\0.104&0.923&0.782&0&\end{pmatrix}\quad
\text{and} \quad
D_2=\begin{pmatrix}0&0.836&0.914&0.178\\0.836&0&0.112&0.939\\0.914&0.112&0&1\\0.178&0.939&1&0\end{pmatrix}.
\]
Let $X = X_1 \sqcup X_2$ be the $8$-point space where we set $d(x_1,x_2) = 2$ whenever $x_1 \in X_1$ and $x_2 \in X_2$. 

By checking all the possible quadrilaterals and using intervals arithmetic, the AI agent Claude verified that $(X,d)$ has roundness $p$ for $p \in \bigl\{2,\frac{11}{4},\frac{61}{20} \bigr\}$, but it is not of roundness $p$ for $p \in \bigl\{\frac{5}{2},3\bigr\}$. Thus $r(X,d)$ must have at least 3 connected components. (In fact, numerically $ r(X,d) \approx [0,2.286]\ \cup\ [2.718,2.778]\ \cup\ [3.042,3.074]$.)
Much more complicated roundness sets are possible.
\end{example}

\bibliographystyle{amsalpha}

\end{document}